\documentclass[11pt]{article}
\usepackage[T1]{fontenc}
\usepackage{lmodern,microtype,amsmath,amssymb,amsthm,mathtools,xcolor}
\usepackage[a4paper,hmargin=25mm,top=23mm,bottom=23mm]{geometry}
\usepackage[hidelinks]{hyperref}
\hypersetup{pdftitle={Nonnegative k-sums in three consecutive intervals}}
\newtheorem{theorem}{Theorem}
\newtheorem{conjecture}[theorem]{Conjecture}
\newtheorem{proposition}[theorem]{Proposition}
\newtheorem{lemma}[theorem]{Lemma}
\newtheorem{corollary}[theorem]{Corollary}
\newtheorem{claim}[theorem]{Claim}

\newcommand{\E}{\mathbb E}
\newcommand{\PP}{\mathbb P}
\newcommand{\Var}{\operatorname{Var}}
\newcommand{\ip}[2]{\langle #1,#2\rangle}
\newcommand{\one}{\mathbf 1}
\title{Proof of the MMS conjecture}
\author{Elizaveta Iarovikova\thanks{Moscow Institute of Physics and Technology; E-mail: \url{liza.fm@yandex.ru}}
\and Andrey Kupavskii\thanks{Moscow Institute of Physics and Technology, Saint-Petersburg State University, Innopolis University; E-mail: \url{kupavskii@ya.ru}}
\and Anyuan Tian \thanks{Moscow Institute of Physics and Technology; E-mail: \url{tyan.a@mipt.ru}}}
\date{December 4, 2026}
\begin{document}
\maketitle

\begin{abstract}
Manickam, Mikl\'os and Singhi conjectured that, among $n\ge4k$ real numbers
with nonnegative sum, at least $\binom{n-1}{k-1}$ of the $k$-sums are
nonnegative. We prove this conjecture. 
\end{abstract}

\section{Introduction}
How many of the $k$-sums of $n$ real numbers can be negative if the sum of all $n$ numbers is nonnegative?
Let $x_1,\ldots,x_n$ be such numbers. For
$A\subseteq[n]=\{1,\ldots,n\}$, write $x(A)=\sum_{i\in A}x_i$ and call
$A$ \emph{nonnegative} if $x(A)\ge0$.
Manickam and Singhi \cite{MS} studied this question through the first distribution
invariant of the Johnson scheme. Manickam \cite[pp.~1--2]{ManD} traces the
origin of this invariant to Bier's work on bilinear maps. The vertices of the Johnson scheme $J(n,k)$
are the $k$-sets of $[n]$, and the relation between two vertices is
determined by the size of their intersection. Subtracting the mean of the
weights can only increase the number of negative $k$-sets. For $1\le k<n$,
the functions $A\mapsto x(A)$ obtained from weights of total zero form the
first nonconstant eigenspace of $J(n,k)$. Geometrically, we are asking how
few of the incidence vectors of the $k$-sets can lie in a closed halfspace
whose boundary passes through their barycentre.
The conjecture below covers much of the range of $n,k$.

\begin{conjecture}[Manickam--Mikl\'os--Singhi, MMS \cite{MM,MS}]\label{conj:mms}
Let $n\ge4k$ and $k\ge1$. For any real weights $x_1,\ldots,x_n$ with
nonnegative total, at least $\binom{n-1}{k-1}$ of the $k$-sets $A\subseteq[n]$
satisfy $x(A)\ge0$.
\end{conjecture}
For $(x_1,\ldots, x_n) = (n-1,-1,\ldots,-1)$, the nonnegative $k$-sets are precisely those
containing the first element. They form a \emph{star} and give the conjectured number of nonnegative sets.
For $n=3k+1$ and $k\ge3$, there is an example with fewer nonnegative sets than a star.\footnote{Give three elements
weight $-(3k-2)$ and the remaining $3k-2$ elements weight $3$
\cite{BM,MM}. The total is zero, and a $k$-set meeting the three has sum at most
$3(k-1)-(3k-2)=-1$. The number of nonnegative sets is therefore
$\binom{3k-2}{k}<\binom{3k}{k-1}$ for $k\ge3$.}

The same star is extremal in the Erd\H{o}s--Ko--Rado theorem \cite{EKR}.
For $n\ge2k$, a family of pairwise intersecting $k$-sets has at most
$\binom{n-1}{k-1}$ members. One way to see the connection is to consider the case $k|n$ and note that in any partition of the ground set into $n/k$ $k$-sets, at least $1$ is nonnegative and at most $1$ is contained in an intersecting family. In fact, this argument implies  the following proposition \cite{BM,MS}.
\begin{proposition}\label{prop:divisible}
If $k$ divides $n$, then at least $\binom{n-1}{k-1}$ of the $k$-sums
of any $n$ real weights with nonnegative total are nonnegative.
\end{proposition}

Unlike for the EKR theorem, Katona's circle argument does not give the complete proof of the MMS conjecture (although it was used to obtain a partial result in \cite{MM} and inspired the circle method used in \cite{P}). In fact MMS has a tighter connection with a fractional variant of the Erd\H os Matching Conjecture. In 1965, Erd\H{o}s \cite{E} asked how large a family of $k$-sets can be if it has no
$s+1$ pairwise disjoint members. For $s=1$ this is precisely the question
answered by the Erd\H{o}s--Ko--Rado theorem. For $n\ge k(s+1)$, consider the
family of all $k$-sets on $k(s+1)-1$ vertices and the family of all $k$-sets
meeting a fixed $s$-set. The Erd\H{o}s matching conjecture asserts that the
larger of their sizes is the maximum. The conjecture holds for $k=2$
\cite{EG} and $k=3$ \cite{LM,F}. For large $s$, Frankl and Kupavskii \cite{FK}
proved it for $n\ge(5k-2)s/3$. A recent preprint of Chi, Sun and Wang \cite{CSW}
covers all $n\ge k(s+1)$ for each fixed $k\ge3$ and sufficiently large $s$.

A \emph{fractional matching} for a family of sets is an assignment of  nonnegative
weights to each set from the family, such that the sum of weights over any star (i.e., of the sets containing any given vertex) 
is at most $1$. The {\it size} of a fractional matching is the sum of the weights.  For integers $s\ge1$ and $n\ge k(s+1)$, the fractional
EMC predicts the same maximum as above for a family in which
every fractional matching has size strictly less than $s+1$ \cite{AFH}.

Summing the vertex constraints shows that a fractional matching has size at
most $n/k$.  Ruci\'nski observed that forbidding
a fractional matching of size exactly $n/k$ gives an equivalent form of
Conjecture~\ref{conj:mms}
\cite[Section~5]{AHS}. We also note that similar ideas arose in \cite[Conjecture~2]{MM}.

\begin{proposition}\label{prop:fractional}
For fixed $n\ge4k$, Conjecture~\ref{conj:mms} is equivalent to the assertion
that every $k$-graph on $n$ vertices without a perfect fractional matching
has at most $\binom{n-1}{k}$ edges.
\end{proposition}
\begin{proof}
The family of all $k$-sets of strictly negative sum cannot contain a perfect fractional matching. Indeed, for weights $x_i$ and such matching $f: {[n]\choose k}\to[0,1]$ we have $\sum_{A\in {[n]\choose k}: i\in A}f(A)=1$ for any $i\in[n]$, and $$0>\sum_{A\in{[n]\choose k}}\sum_{i\in A}f(A)x_i  = \sum_{i\in [n]}\sum_{A\in{[n]\choose k}: i\in A}f(A)x_i=\sum_{i\in [n]} x_i\ge 0.$$ Thus, if any family with no perfect fractional matching has size  at most ${n-1\choose k}$, then there are at least ${n-1\choose k-1}$ sets with nonnegative sum.

Conversely, a $k$-uniform family without a perfect fractional matching has, by linear
programming duality, a fractional vertex cover of total weight less than $n/k$. This cover, after an affine change, gives us weights $x_i$ in which every member of the initial family has strictly negative sum. Thus the lower bound on the number of nonnegative sets from Conjecture~\ref{conj:mms} implies the upper bound on the size of the initial family. \end{proof}

Bier and Manickam \cite{BM} proved Conjecture~\ref{conj:mms} when $k\mid n$ and for all sufficiently large $n$ as a function of $k$. Manickam and Miklós \cite{MM} obtained the explicit range $n>(k-1)(k^k+k^2)+k$, and Tyomkyn \cite{T} improved it to $n>k(4e\log k)^k$. Alon, Huang and Sudakov \cite{AHS} proved the conjecture for
$n\ge33k^2$, and Chowdhury, Sarkis and Shahriari \cite{CSS} improved the
bound to $8k^2$. Pokrovskiy \cite{P} obtained a linear bound, $n\ge10^{46}k$,
and Hartke and Stolee \cite{HS} verified the conjecture for $k\le7$.

In this paper we prove Conjecture~\ref{conj:mms} and give lower bounds for
the two preceding intervals.
\begin{theorem}\label{thm:main}
Let $n\ge4k$ and $k\ge1$. Among any $n$ real numbers of nonnegative total,
at least $\binom{n-1}{k-1}$ of the $k$-sums are nonnegative.
\end{theorem}

\noindent\textbf{Declaration of AI use.} The authors obtained the proofs using ChatGPT. The  authors  then  extensively rewrote the proofs and reorganized the manuscript with further assistance from ChatGPT. The authors independently verified all mathematical statements and proofs and take full responsibility for its correctness and content.

\section{The three intervals}\label{sec:intervals}
We prove Theorem~\ref{thm:main} on $4k\le n\le5k$ by comparing two bounds
on the second moment of the negative parts of the $k$-sums. Write
\[
 N_k=\left|\left\{A\in\binom{[n]}k:\ x(A)\ge0\right\}\right|
\]
for the number of nonnegative $k$-sets.
\begin{theorem}\label{thm:aux}
Let $x_1,\ldots,x_n$ be real numbers with nonnegative total and let $k\ge1$. Then
\[
 N_k\ge\tfrac12\binom{n-1}{k-1}\quad(2k\le n\le3k),\qquad
 N_k\ge\tfrac{16}{21}\binom{n-1}{k-1}\quad(3k\le n\le4k).
\]
\end{theorem}
The factor $1/2$ is best possible uniformly in $k$, as the example at
$n=2k+1$ in Section~\ref{sec:positive-part} shows.

The following proposition \cite[Lemma~4]{MM} propagates the bound from a smaller range $4k \le n \le 5k$ to the full range. We provide the proof for the sake of completeness.

\begin{proposition}\label{prop:reduction}
Fix $k\ge1$. If the conclusion of Theorem~\ref{thm:main} holds for every $n$
with $4k\le n\le5k$, then it holds for every $n\ge4k$.
\end{proposition}
\begin{proof}
Let $n>5k$ and assume by induction
that the bound holds on $n-k$ elements. Fix the star at $1$.
The complement of each negative $k$-set $A$ containing $1$ has positive total, so $A$ is
disjoint from at least $\binom{n-k-1}{k-1}$ nonnegative $k$-sets, by
the bound on its complement. On the other hand, each nonnegative $k$-set
avoiding $1$ is disjoint from exactly $\binom{n-k-1}{k-1}$ members of
the star at $1$. Counting disjoint pairs shows that there are at least as
many nonnegative sets outside the star as there are negative sets in it.
Together with the nonnegative members of the star, this gives at least
$\binom{n-1}{k-1}$ nonnegative sets.
\end{proof}

The complement of a negative $k$-set has $n-k$ elements and positive total.
We therefore apply the first estimate of Theorem~\ref{thm:aux} on these complements
when $3k\le n\le4k$, and the second when $4k\le n\le5k$.

\section{A positive-part inequality}\label{sec:positive-part}
Fix $2\le r\le N/2$.  The Johnson graph and the Kneser graph
both have the $r$-sets of $[N]$ as vertices. Two vertices
are adjacent in the Johnson graph if their intersection has
size $r-1$, and in the Kneser graph if they are disjoint. Let $S$ be a uniformly random $r$-set of $[N]$. We use the inner product $\ip fg=\E[f(S)g(S)]$. The normalized Johnson and Kneser Laplacians
$\mathcal L_J$ and $\mathcal L_K$ are defined on functions
$f:\binom{[N]}r\to\mathbb R$ by taking $(\mathcal L_J f)(T)$
and $(\mathcal L_K f)(T)$ to be $f(T)$ minus the average of
$f$ over the neighbors of $T$ in the respective graphs. Both operators belong to the Bose--Mesner algebra of the
Johnson scheme, and hence commute and admit a common
orthogonal eigenspace decomposition.
By Delsarte's formula \cite[Theorem~4.6]{Delsarte}, the eigenvalues of these operators on the $j$th Johnson eigenspace are, respectively,
\begin{equation}\label{eigen}
\frac{j(N-j+1)}{r(N-r)},\qquad
1-(-1)^j\frac{\binom rj}{\binom{N-r}j},\qquad 0\le j\le r.
\end{equation}

\begin{proposition}[Variance bound for the Johnson and Kneser Laplacians]\label{prop:variance}
For every real function $f$ on the $r$-sets of $[N]$, where $N\ge2r$ and $r\ge2$, we have
\begin{equation}\label{spect}
\Var f\le\frac{N-r}{N(N-1)}
\left(r^2\ip f{\mathcal L_J f}+(N-r-1)\ip f{\mathcal L_K f}\right).
\end{equation}
\end{proposition}
\begin{proof}
Both Laplacians vanish on constants. Substituting $j=1,2$ in \eqref{eigen} gives eigenvalue $1$ for the weighted sum $\frac{N-r}{N(N-1)}\left(r^2\mathcal{L}_{J}+ (N-r-1)\mathcal{L}_K\right)$ in \eqref{spect}. For $2\le j\le r$, each eigenvalue in \eqref{eigen} is at least its value at $j=2$, since $j(N-j+1)$ is increasing and $\binom rj/\binom{N-r}j$ is nonincreasing. The result follows by decomposing $f-\E f$ into the Johnson eigenspaces.
\end{proof}

For $N>2r$, the usual Johnson and Kneser Poincar\'e inequalities are sharp on the first and second eigenspaces, respectively. Equality in \eqref{spect} holds for every function in the direct sum of these two eigenspaces.

Having fixed $\{x_1, \ldots, x_N\}$, to count the subsets $A \in {[N] \choose r}$ on which a sum $Y = x(A)$ is positive, write $Y_+=\max\{Y,0\}$.
Taking the expectation over the random choice of $A$, we have $\E Y_+=\E[Y_+\one_{\{Y>0\}}]$, and Cauchy--Schwarz gives
\begin{equation}\label{eq:cs}
 \PP(Y>0)\ge\frac{(\E Y_+)^2}{\E[Y_+^2]}
 \qquad\text{whenever }0<\E[Y_+^2]<\infty.
\end{equation}
For a subset sum of mean zero, the following consequence of Proposition~\ref{prop:variance}
gives a lower bound on the ratio in \eqref{eq:cs}.
\begin{corollary}\label{positive}
Let $N\ge2r$ and $r\ge2$. Fix real numbers $a_1,\ldots,a_N$ and $c$. Choose an $r$-set $S\subseteq[N]$ uniformly at random and put $Y=c+\sum_{i\in S}a_i$. Then
\begin{equation}\label{ppart}
\frac{r(N-r-1)}{N(N-1)}\E Y_+^2\le (\E Y_+)^2-\frac r{N-1}\E Y\,\E Y_+.
\end{equation}
\end{corollary}
\begin{proof}
Let $\bar a$ be the mean of the entries. Since $\E Y=c+r\bar a$, the centered sum $Y-\E Y=\sum_{i\in S}(a_i-\bar a)$ belongs to the first Johnson eigenspace. Thus $\mathcal L_JY=N(Y-\E Y)/(r(N-r))$ by \eqref{eigen}.

Put $f=Y_+$. Wherever $f>0$ we have $f=Y$, and the average of $f$ over any set of neighbors is at least the corresponding average of $Y$. Hence $f\cdot\mathcal L_J f\le f\cdot\mathcal L_J Y$
pointwise. Also $f\mathcal L_K f\le f^2$, since every neighbor average of $f$ is nonnegative. Substitution in \eqref{spect}, using $fY=f^2$, gives~\eqref{ppart}.
\end{proof}

Inequality \eqref{ppart} is sharp for every $N,r$ in its range. Indeed, take $c=0$, $a_1=a_2=1-1/r$ and $a_3 = \ldots = a_N = -1/r$. In this case $Y=|S\cap\{1,2\}|-1$. Then $\E Y=2r/N-1$, and $Y_+$ is the indicator that $S$ contains both $1$ and $2$. Substituting $\E Y_+^2=\E Y_+=r(r-1)/(N(N-1))$ gives equality.

If $\E Y=0$ and $Y$ is nonconstant, then $\E[Y_+^2]>0$ and the last term of \eqref{ppart} vanishes. Combining inequality~\eqref{eq:cs} with Corollary~\ref{positive} gives
\begin{equation}\label{eq:positive-probability}
 \PP(Y>0)\ge \frac{(\E Y_+)^2}{\E[Y_+^2]}
             \ge \frac{r(N-r-1)}{N(N-1)}.
\end{equation}
At $N=2r$ the example above gives equality throughout \eqref{eq:positive-probability}, since it has mean zero and $Y_+$ is an indicator.

\begin{proof}[Proof of Theorem~\ref{thm:aux} for $2k\le n\le3k$]
Let $A$ be a uniformly random $k$-set of $[n]$. Recall that $N_k$ counts the sets with $x(A)\ge0$ for the original weights.
If the weights are equal or $k=1$, the assertion is immediate. Otherwise let $\bar x\ge0$ be their mean and put
$Y=x(A)-k\bar x=\sum_{i\in A}(x_i-\bar x)$. This is a nonconstant sum of mean zero, and $Y>0$ implies $x(A)>0$. Applying \eqref{eq:positive-probability} with $N=n$ and $r=k$ gives
\[
 N_k=\binom nk\PP(x(A)\ge0)
 \ge\binom nk\PP(Y>0)
 \ge\frac{n-k-1}{n-1}\binom{n-1}{k-1}.
\]
For $n\ge2k+1$, the coefficient $(n-k-1)/(n-1)$ is at least $1/2$. At $n=2k$, Proposition~\ref{prop:divisible} gives the stronger bound $N_k\ge\binom{2k-1}{k-1}$.
\end{proof}

The factor $1/2$ is best possible uniformly in $k$.\footnote{For $n=2k+1$, give two entries weight $-(2k-1)$ and all the others weight $2$ \cite{BM,MM}. The nonnegative $k$-sets are exactly those avoiding both distinguished entries, and $\binom{2k-1}{k}/\binom{2k}{k-1}=(k+1)/(2k)\to1/2$.}
At $n=3k+1$ the same argument gives the factor $2/3$. We treat this
value by a partition argument in Section~\ref{sec:proof-all}.
For $3k+2\le n<4k$, we reach $16/21$ using estimates for a single
step of the random walk on the Johnson graph, proved in Section~\ref{sec:exchanges}.

\section{Moment inequalities from one-element exchanges}\label{sec:exchanges}
Let $n\ge2k$, $k\ge2$, and order the weights so that $x_1\ge\cdots\ge x_n$. For a uniformly random
$k$-set $A$, write $X=x(A)=\sum_{i\in A}x_i$. Dividing the number
of nonnegative $k$-sets by the size of a star gives
\[
 R=\frac{N_k}{\binom{n-1}{k-1}}=\frac nk\,\PP(X\ge0).
\]
Theorem~\ref{thm:main} asserts that $R\ge1$ for $n\ge4k$.
To give the positive and negative parts of $X$ the same mean, we first
center the weights. The mean weight $\bar x$ is nonnegative, so subtracting it from every
weight lowers each $k$-sum by $k\bar x$ and can only decrease $R$.
It therefore suffices to consider weights of total zero. The case of equal weights is immediate.
Otherwise $\E X_+=\E X_->0$, where $X_-=\max\{-X,0\}$.
Throughout the rest of the proof we scale the weights so that
$\E X_+=\E X_-=1$, with expectation over all $k$-sets of $[n]$.
This positive rescaling preserves the sign of every subset sum.

Define the rescaled largest weight $\hat{x}_1$ by
\[
 \hat{x}_1:=\E[X\one_{\{1\in A\}}]
   =\frac{k}{n}\E[X\mid 1\in A]
   =\frac{k(n-k)}{n(n-1)}x_1.
\]
Indeed, given $i\in A$, the other $k-1$ elements are chosen uniformly
from the $n-1$ labels of total weight $-x_i$. Thus
$\E[X\mid i\in A]=(n-k)x_i/(n-1)$ for every $i$. 
Since $-X_-\le X\one_{\{i\in A\}}\le X_+$, we have
$-1\le k(n-k)x_i/[n(n-1)]\le \hat{x}_1\le1$ for all $i$, with $\hat{x}_1>0$.

Suppose that $R\le t\le1$. The positive sums then carry the fixed mean
$\E X_+=1$ on a fraction at most $kt/n$ of all $k$-sets.
By Cauchy--Schwarz \eqref{eq:cs}, $\E X_+^2\ge n/(kt)$.
Lemma~\ref{weighted} bounds the same moment from above in terms of the total
second moment $\E X^2=\E X_+^2+\E X_-^2$. Comparing the two estimates gives
the lower bound \eqref{test-eq} on $\E X_-^2$. Besides the general upper
bound \eqref{basic} on this moment, Lemma~\ref{negative} gives one using
the proportion of $k$-sets containing $1$ that have negative sum.

The lower and upper estimates for $(k/n)\E X_-^2$ depend on $\hat{x}_1$.
Lemma~\ref{test} reduces their comparison to two points, $a$ and $b$.
At one of these points the lower estimate must be at most the corresponding
upper estimate, as stated in \eqref{ends}. Section~\ref{sec:proof-all}
rules out both possibilities.

For the general upper bound, apply \eqref{ppart} to $-X$. This gives
\begin{equation}\label{basic}
 \frac{k}{n}\,\E X_-^2
 \le\frac{n-1}{n-k-1}.
\end{equation}

Put  $\beta=\PP(X<0\mid 1\in A)$. Conditioning on whether $1\in A$ gives
\begin{equation}\label{ratio}
 R=1-\beta+\frac{n-k}{k}\PP(X\ge0\mid 1\notin A).
\end{equation}
Suppose any $n-k$ weights of nonnegative total give at least
$c\binom{n-k-1}{k-1}$ nonnegative $k$-sets. Choose $A_1$ uniformly
among the $k$-sets containing $1$, then $V$ uniformly from the $k$-sets disjoint
from $A_1$. Then $V$ is uniform among the $k$-sets avoiding $1$.
If $A_1$ is negative, its complement has positive total and at least a
fraction $ck/(n-k)$ of its $k$-sets are nonnegative. Thus
\begin{equation}\label{comp}
 \PP\bigl(x(V)\ge0\bigr)\ge\PP\bigl(x(A_1)<0,\,x(V)\ge0\bigr)
 \ge\frac{ck}{n-k}\,\beta .
\end{equation}
Consequently $R\ge1-(1-c)\beta$. For $c=1$ this is the induction step
of Proposition~\ref{prop:reduction}. For $c<1$, a small value of $R$
forces a large proportion of the sets through $1$ to be negative.

The next lemma bounds how far the contribution of the nonnegative sets
to the total second moment can exceed their proportional share.
This excess is the covariance of $X^2$ with $\one_{\{X\ge0\}}$.
\begin{lemma}\label{weighted}
Let $n,k$ be integers with $2\le k\le n/2$. Let $x_1,\ldots,x_n$
be real weights of total zero and choose $H>0$ so that
$-H/k\le x_i\le H/(n-k)$ for every $i\in[n]$.
Let $A$ be a uniformly random $k$-subset of $[n]$, and put
$X=\sum_{i\in A}x_i$ and $X_+=\max\{X,0\}$. With the normalization
$\E X_+=1$, we have
\begin{equation}\label{we}
 \frac{\E X_+^2-\PP(X\ge0)\,\E X^2}{\E X_+}
 \le \frac{H}{n-1}+\frac{\E X^2}{H}.
\end{equation}
\end{lemma}

\begin{proof}
Given $A$, choose $i\in A$ and $j\notin A$ independently and uniformly
at random. Then $A'=A-i+j$ is a uniformly random neighbour of $A$
in the Johnson graph. Put $X'=x(A')$. Given $A$, the removed weight
has mean $X/k$ and the inserted weight has mean $-X/(n-k)$. Hence
$\mathcal L_JX=\E[X-X'\mid A]=nX/[k(n-k)]$.
Since $(A,A')$ and $(A',A)$ have the same distribution,
$\E[(X-X')X'_+]=-\E[(X-X')X_+]$. Conditioning on $A$ and using
$XX_+=X_+^2$, we obtain
\begin{equation}\label{eq:johnson-edge-average}
 \tfrac12\,\E[(X-X')(X_+-X'_+)]=\E[(X-X')X_+]=\ip{X_+}{\mathcal L_JX}
 =\frac{n}{k(n-k)}\,\E X_+^2.
\end{equation}
From the convexity of the positive part, we have
\begin{equation}\label{eq:exchange-convexity}
 X_+-X'_+\le\one_{\{X\ge0\}}(X-X')
 =\one_{\{X\ge0\}}(x_i-x_j).
\end{equation}
Write $[\ell,r]=[-H/k,H/(n-k)]$ for the weight interval and put
$w_{ij}=(x_i-\ell)(r-x_j)\ge0$.
Multiplying \eqref{eq:exchange-convexity} by $w_{ij}$,
summing over $i\in A,\ j\notin A$, and averaging over $A$, we obtain
\begin{equation}\label{eq:weighted-exchange}
 \E\sum_{i\in A,\,j\notin A}w_{ij}(X_+-X'_+)
 \le
 \E\left[\one_{\{X\ge0\}}
 \sum_{i\in A,\,j\notin A}w_{ij}(x_i-x_j)\right].
\end{equation}

On the left-hand side of \eqref{eq:weighted-exchange},
pair each exchange with its reverse, which interchanges
$i$ and $j$ as well as $X$ and $X'$. Since
  $w_{ij}-w_{ji}=(r-\ell)(x_i-x_j)=(r-\ell)(X-X')$, the left-hand side of \eqref{eq:weighted-exchange}  equals $n(r-\ell)\E X_+^2$
by \eqref{eq:johnson-edge-average}.

For the right-hand side of \eqref{eq:weighted-exchange},
note that the sums $\sum_{i\in A}(x_i-\ell)$ and
$\sum_{j\notin A}(r-x_j)$ both equal $H+X$. Therefore,
\[
\begin{aligned}
 \sum_{i\in A,\,j\notin A}w_{ij}(x_i-x_j)
 &=(H+X)\left(
 \sum_{i\in A}x_i(x_i-\ell)
 -\sum_{j\notin A}x_j(r-x_j)\right)\\
 &=(H+X)\left((r-\ell)X+\sum_{s=1}^n x_s^2\right).
\end{aligned}
\]
Substituting the expressions for both sides into
\eqref{eq:weighted-exchange}
and using
$\E X^2=\frac{k(n-k)}{n(n-1)}\sum_s x_s^2$,
division by $r-\ell=nH/[k(n-k)]$ yields
\[
 n\E X_+^2\le
 \E\!\left[\one_{\{X\ge0\}}(H+X)
       \left(X+\frac{(n-1)\E X^2}{H}\right)\right].
\]
Expanding gives
\eqref{we}.
\end{proof}

In addition to the general bound \eqref{basic}, we need an upper bound on
$\E X_-^2$ that takes into account the proportion $\beta$ of sets
through $1$ that are negative. For fixed $\hat{x}_1$, the bound given by
the next lemma decreases as $\beta$ increases.
\begin{lemma}\label{negative}
Let $k\ge3$. Among the sets containing $1$, the mean sum is
$(n/k)\hat{x}_1$ and the proportion with negative sum is $\beta$.
Write $\delta=\E[X_-\mid 1\in A]$. Then
\begin{align}
 \delta&\le\frac{n}{n-1}-\frac{n}{k}\,\hat{x}_1\beta,\label{negmass}\\
 \E X_-^2&\le Q(\hat{x}_1,\delta):=\frac{n(n-1)}{k-1}\left[
 \frac{\hat{x}_1}{n-k}\left(1+\frac{n-2k}{n}\delta\right)
 +\frac{(n-2)\delta}{n(n-k-1)}
 \left(\hat{x}_1+\frac{k(n-2)}{n(k-1)}\delta\right)\right].\label{negmoment}
\end{align}
Since $Q(\hat{x}_1,\delta)$ is increasing in $\delta\ge0$, \eqref{negmass} and
\eqref{negmoment} give $\E X_-^2\le
Q\bigl(\hat{x}_1,\frac{n}{n-1}-\frac nk \hat{x}_1\beta\bigr)$.
\end{lemma}
\begin{proof}
Write $d(S)=\max\{-x(S),0\}$ for any $S\subseteq [n]$.
Choose $B$ uniformly among the
$k$-sets containing $1$, choose $j$ independently and uniformly
from $[n]$, and interchange the labels $1$ and $j$ in $B$ to
obtain $A$. Given $j$, the set $A$ is uniform among the $k$-sets
containing $j$. Since every $k$-set contains $k$ possible labels
$j$, $A$ is uniform among all $k$-sets.

For \eqref{negmass}, suppose $x(B)=-s<0$. If $j\in B$, then $d(A)=s$.
If $j\notin B$, then $d(A)=s+x_1-x_j$, since
$x_1$ is a largest weight. The weights outside $B$ sum to $s$, so
\[
 \E[d(A)\mid B]=s+\frac1n\sum_{j\notin B}(x_1-x_j)
 =\frac{n-1}{n}s+\frac{n-k}{n}x_1 .
\]
Taking expectations and using $d(A)\ge0$, we obtain
\[
 1=\E d(A)\ge \E[\one_{\{x(B)<0\}}d(A)]
 =\E\bigl[\one_{\{x(B)<0\}}\E[d(A)\mid B]\bigr]
 =\frac{n-1}{n}\delta+\frac{n-k}{n}x_1\beta.
\]
Substituting $(n-k)x_1/(n-1)=(n/k)\hat{x}_1$ gives \eqref{negmass}.

For \eqref{negmoment}, take $B$ as before, choose $j$ uniformly
outside $B$, and put $C=B-1+j$. Then $C$ is uniform among
the $k$-sets avoiding $1$. 
Since $B$ contains $1$, $-x(B)=-x_1+\sum_{i\in B\setminus\{1\}}(-x_i)$
is a constant plus a sum over a uniformly random $(k-1)$-set on $n-1$
labels. Its mean is $-n\hat{x}_1/k$ and its positive part is $d(B)$.
Applying \eqref{ppart} with $r=k-1$, $N=n-1$ and $\E d(B)=\delta$ gives
\begin{equation}\label{conditional}
 \frac{k(n-k-1)}{n(n-1)}\,\E[d(B)^2]
 \le\delta\left(\hat{x}_1+\frac{k(n-2)}{n(k-1)}\delta\right).
\end{equation}
Since $x(C)=x(B)-x_1+x_j$, we have
$0\le d(C)-d(B)\le x_1-x_j$. Thus
\begin{equation}\label{eq:negative-part-exchange}
 d(C)^2-d(B)^2\le(x_1-x_j)\bigl(d(C)+d(B)\bigr).
\end{equation}
Given \(C\), the index \(j\) is uniform in \(C\), since each
\(j\in C\) corresponds to a unique set \(B=C-j+1\).
Given \(B\), the index \(j\) is uniform outside \(B\). Conditioning on $C$ and $B$, respectively, and using
$x(S)d(S)=-d(S)^2$, we obtain
\[
\begin{aligned}
 \E[x_jd(C)]
 &=\E[d(C)\E[x_j\mid C]]
 =\frac1k\E[x(C)d(C)]
 =-\frac1k\E[d(C)^2],\\
 \E[x_jd(B)]
 &=\E[d(B)\E[x_j\mid B]]
 =-\frac1{n-k}\E[x(B)d(B)]
 =\frac1{n-k}\E[d(B)^2].
\end{aligned}
\]
Taking expectations in \eqref{eq:negative-part-exchange}
and substituting the expressions for $\E[x_jd(C)]$
and $\E[x_jd(B)]$, we obtain
\begin{equation}\label{eq:negative-moment-transfer}
 \left(1-\frac1k\right)\E[d(C)^2]
 \le x_1\,\E[d(C)+d(B)]
 +\left(1-\frac1{n-k}\right)\E[d(B)^2].
\end{equation}
Since $B$ and $C$ are uniformly distributed among the
$k$-sets containing and avoiding $1$, respectively,
we have, for $m=1,2$, \[
 \E X_-^m=\frac{k}{n}\E[d(B)^m]
 +\frac{n-k}{n}\E[d(C)^m].\]
 Multiplying \eqref{eq:negative-moment-transfer} by $n-k$,
eliminating $\E d(C)$ and $\E[d(C)^2]$ using the above
identities, and using $\E X_-=1$ and $\E d(B)=\delta$,
we obtain
\[
 \frac{n(k-1)}k\,\E X_-^2
 \le x_1\bigl(n+(n-2k)\delta\bigr)+(n-2)\E[d(B)^2].
\]
Substituting \eqref{conditional} and $x_1=n(n-1)\hat{x}_1/[k(n-k)]$
gives \eqref{negmoment}.
\end{proof}

We now use Lemma~\ref{weighted} to bound the negative second moment from
below, assuming $R\le t\le1$. By \eqref{eq:cs}, we have
$1/\E X_+^2\le\PP(X>0)\le\PP(X\ge0)=kR/n\le kt/n$, so
$\E X^2/\E X_+^2=1+\E X_-^2/\E X_+^2\le1+(kt/n)\E X_-^2$.
For $y\ge\max\{\hat{x}_1,k/(n-k)\}$, the bounds
$-1\le k(n-k)x_i/[n(n-1)]\le \hat{x}_1$ allow us to take
$H=n(n-1)y/k$ in Lemma~\ref{weighted}. Using $\E X_+=1$ in \eqref{we} and dividing by
$\E X_+^2$, we obtain
\[
 1\le
 \frac{H}{(n-1)\E X_+^2}
 +\left(\PP(X\ge0)+\frac1H\right)
 \frac{\E X^2}{\E X_+^2}
 \le
 ty+\frac{k}{n}\left(t+\frac1{(n-1)y}\right)
 \left(1+\frac{kt}{n}\E X_-^2\right).
\]
Rearranging this inequality, we obtain
\begin{equation}\label{test-eq}
 \E X_-^2\ge\frac nk\,\ell_t(y),\qquad \text{where }\quad
 \ell_t(y):=\frac1t\left(\frac nk\,\frac{y(1-ty)}{ty+1/(n-1)}-1\right).
\end{equation}

Suppose that counting negative sets through \(1\) gives \(\beta\ge\beta_0>0\).
Since the mean deficit \(\delta\) is nonnegative, \eqref{negmass} gives
\(\hat{x}_1\le k/((n-1)\beta_0)\). We take this upper bound as the right
endpoint \(b\).

\begin{lemma}\label{test}
Suppose $k\ge3$ and $R\le t\le1$. Let $k/(n-k)\le a\le b$ satisfy
\begin{equation}\label{eq:test-assumptions}
 \beta\ge\frac{k}{(n-1)b},\qquad
 \frac{k(n-2)}{(k-1)(n-1)b}\ge1+\frac{n-2k}{n-2}.
\end{equation}
Put $d_b(y)=\frac{n}{n-1}(1-y/b)$. Then $\hat{x}_1\le b$, and for $a\le \hat{x}_1\le b$ we have
\begin{equation}\label{eq:test-moment-comparison}
 \frac nk\,\ell_t(\hat{x}_1)\le\E X_-^2\le Q(\hat{x}_1,d_b(\hat{x}_1)).
\end{equation}
Moreover, at least one of the following inequalities holds
\begin{equation}\label{ends}
 \ell_t(a)\le\max\left\{\frac{n-1}{n-k-1},\frac kn Q(a,d_b(a))\right\}
 \qquad\text{or}\qquad
 \ell_t(b)\le\frac kn Q(b,0).
\end{equation}
\end{lemma}\begin{proof}
By \eqref{negmass} and the first inequality in
\eqref{eq:test-assumptions}, we have
$0\le\delta\le\frac{n}{n-1}-\frac nk \hat{x}_1\beta
\le d_b(\hat{x}_1)$, so $\hat{x}_1\le b$.
If $\hat{x}_1\le a$, taking $y=a$ in \eqref{test-eq}
and using \eqref{basic} gives
$\ell_t(a)\le\frac kn\E X_-^2\le(n-1)/(n-k-1)$,
which implies the first inequality in \eqref{ends}.

For $a\le \hat{x}_1\le b$, taking $y=\hat{x}_1$ in \eqref{test-eq}
gives the lower bound in \eqref{eq:test-moment-comparison}.
The upper bound follows from \eqref{negmoment} and
$Q(\hat{x}_1,\delta)\le Q(\hat{x}_1,d_b(\hat{x}_1))$, since $\delta\le d_b(\hat{x}_1)$
and $Q$ is increasing in its second variable. 
The function $\ell_t$ is concave, since
$\ell_t''(y)=-2n^2(n-1)/[k(1+(n-1)ty)^3]<0$.
The function $Q(y,d_b(y))$ is a polynomial in $y$
of degree at most two, and its coefficient of $y^2$ has the sign of
\[
 \frac{n-k}{n-k-1}
 \left(\frac{k(n-2)}{(k-1)(n-1)b}-1\right)
 -\frac{n-2k}{n-2},
\]
which is nonnegative by the second inequality in
\eqref{eq:test-assumptions}.
Thus $\ell_t(y)-\frac kn Q(y,d_b(y))$ is concave on
$[a,b]$ and, by \eqref{eq:test-moment-comparison},
is nonpositive at $\hat{x}_1$.
By concavity, it is nonpositive at $a$ or $b$.
Since $d_b(b)=0$, we obtain \eqref{ends}.
\end{proof}

At the right endpoint \(b\), the upper bound on the mean deficit in the
star vanishes. This explains \(Q(b,0)\) in \eqref{ends}. We choose the cutoff \(a\)
so that the general bound \eqref{basic} suffices for \(\hat{x}_1\le a\).
On \([a,b]\) we use \eqref{negmoment}, so both upper bounds enter the
comparison at \(a\) in \eqref{ends}.

\section{Proof of the interval bounds}\label{sec:proof-all}
Section~\ref{sec:positive-part} gives the first bound of Theorem~\ref{thm:aux}. In this section we settle the second bound and derive Theorem~\ref{thm:main} from it.

\subsection*{The interval $3k\le n<4k$}

For $n=3k+1$ we prove a stronger claim that we later reuse when proving the main theorem for $n=4k+1$.

\begin{lemma}
Let $x_1,\ldots,x_{3k+1}$ be real numbers with nonnegative total and let $k\ge2$. Then
\begin{equation}\label{31}
 N_k\ge\left(\frac79+\frac1{3k}+\frac5{18(3k-1)}\right)\binom{3k}{k-1}.
\end{equation}
\end{lemma}
\begin{proof}
If the collection $x_1,\ldots,x_{3k+1}$ has fewer than three negative entries, then at least $3k-1$ entries are nonnegative. Thus $N_k\ge\binom{3k-1}{k}$, and the required bound follows from
\[
 \frac{\binom{3k-1}{k}}{\binom{3k}{k-1}}
 =\frac{2(2k+1)}{3k}
 =\frac79+\frac1{3k}+\frac5{18(3k-1)}
   +\frac{(2k+1)(5k-2)}{6k(3k-1)}.
\]

Otherwise, fix three negative entries, without loss of generality $x_{3k-1},x_{3k},x_{3k+1}$. We treat the $k$-subsets of $[3k+1]$ according to the size of their intersection with $T=\{3k-1,3k,3k+1\}$. For $i=0,1,2$ put
\[
 p_i=\PP\bigl(x(S)\ge0\mid |S\cap T|=i\bigr),
\]
where $S$ is a uniformly random $k$-subset of $[3k+1]$.

Consider a uniformly random ordered partition of $[3k+1]\setminus T$ into sets $A,B,C$ of sizes $k,k,k-2$, respectively. Extend $C$ by a uniformly random pair from $T$ to obtain $C'$. The sets $A,B,C'$ cover all but one element of $[3k+1]$. The omitted entry is negative, so at least one of the three sets has positive sum. By symmetry, $A$ and $B$ are each uniform among the $k$-sets avoiding $T$, and $C'$ is uniform among the $k$-sets meeting $T$ twice. Taking the expected number of nonnegative sets gives
\[
 2p_0+p_2\ge1.
\]
Now take block sizes $k,k-1,k-1$ and extend the last two blocks by distinct elements of $T$, chosen uniformly in order. Again the omitted entry is negative, and each extended block is uniform among the $k$-sets meeting $T$ once. Hence
\[
 p_0+2p_1\ge1.
\]

Put $M_i=\binom3i\binom{3k-2}{k-i}/\binom{3k}{k-1}$ for $i=0,1,2$, the normalized number of $k$-sets meeting $T$ in exactly $i$ elements. Counting the nonnegative sets in these classes gives
\[
 \frac{N_k}{\binom{3k}{k-1}}\ge M_0p_0+M_1p_1+M_2p_2.
\]
To apply the two inequalities above, observe that
\[
 \frac{M_0}{M_1}=\frac{2k-1}{3k},\qquad
 \frac{M_2}{M_1}=\frac{k-1}{2k},\qquad
 0\le \frac{M_0}{2M_1}-\frac14=\frac{k-2}{12k}\le\frac{M_2}{M_1}.
\]
It follows that
\begin{align*}
 M_0p_0+M_1p_1+M_2p_2
 &\ge \left(\frac{M_0}2-\frac{M_1}4\right)(2p_0+p_2)
       +\frac{M_1}2(p_0+2p_1)\\
 &\ge \frac{M_0}2+\frac{M_1}4
 =\frac{(2k+1)(7k-2)}{6k(3k-1)}
 =\frac79+\frac1{3k}+\frac5{18(3k-1)}.\qedhere
\end{align*}
\end{proof}

\begin{proof}[Proof of Theorem~\ref{thm:aux} for $3k\le n\le4k$]
If $n=3k$ or $n=4k$, then $N_k\ge\binom{n-1}{k-1}$ by Proposition~\ref{prop:divisible}. If $n=3k+1 < 4k$, then $k\ge2$, and the claim follows from \eqref{31}, since $7/9>16/21$.

It remains to consider $3k+2\le n<4k$, which implies $k\ge3$. Suppose that $R=N_k/\binom{n-1}{k-1}<16/21$. Recall that $\beta$ is the proportion of negative $k$-sets among those containing $1$. The complement of each such set has positive total and $n-k$ elements, where $2k\le n-k\le3k$. Thus the first bound of Theorem~\ref{thm:aux} gives $c=1/2$ in \eqref{comp}. Put $t = 16/21$. By \eqref{ratio},
\[
 16/21= t>R\ge1-\beta+\frac{\beta}{2},
 \qquad\text{so}\qquad \beta>2(1-t)=\frac{10}{21}.
\]
We apply Lemma~\ref{test} with
\[
 a=\frac12,\qquad b=\frac{21k}{10(n-1)}.
\]
Indeed, $k/(n-k)\le a<b$ and $k/((n-1)b)=10/21<\beta$. The last hypothesis of the statement can be verified directly for $n \ge 3k+2$.

\[
\begin{aligned}
\frac{10(n-2)}{21(k-1)}-1-\frac{n-2k}{n-2} &\ge \frac{4(n-2)}{9(k-1)}-1-\frac{n-2k}{n-2}
=\frac{4(n-2)^2-18(k-1)(n-k-1)}{9(k-1)(n-2)}\\
&=\frac{2(n-3k+1)(2n-3k-1)}{9(k-1)(n-2)}
\ge 0.
\end{aligned}
\]

By \eqref{ends} one of the following options holds.

\begin{equation}\label{ends_in_3_4}
 \ell_t(a) \le \frac{n-1}{n-k-1} 
 \qquad\text{or}\qquad
 \ell_t(a) \le \frac kn Q(a, d_b(a))
 \qquad\text{or}\qquad
 \ell_t(b)\le\frac kn Q(b,0).
\end{equation}

Claims~\ref{cl:middle-a-lower}--\ref{cl:middle-b} are purely technical.
The first two rule out the alternatives at \(a\) in \eqref{ends_in_3_4},
and the third rules out the alternative at \(b\).

\begin{claim}\label{cl:middle-a-lower}
For $n \ge 3k+2, k \ge 3$ and $a=1/2$ we have $\ell_t(a) > 5/3.$
\end{claim}

\begin{proof}
Since $3k+2\le n$ and $n\ge11$, we have
    \[
 \frac{k}{n}\left(t+\frac2{n-1}\right)
 \le\frac t3+\frac{2(1-t)}{3n}<\frac3{11}.
\]
It follows from \eqref{test-eq} that
\[
 \ell_t(a)=\frac1t\left(\frac{1-t/2}{(k/n)(t+2/(n-1))}-1\right)
 >\frac1t\left(\frac{11}{3}(1-t/2)-1\right)=\frac53. \qedhere
\]
\end{proof}

On the other hand, $(n-1)/(n-k-1)\le3/2$, which contradicts first inequality in \eqref{ends_in_3_4}. Next we give an upper bound on the right-hand side of the second inequality in \eqref{ends_in_3_4}. 

\begin{claim}\label{cl:middle-a-upper}
    For $n \ge 3k+2, k \ge 3$ and $a = 1/2, b=21k/(10(n-1))$ we have $\tfrac{k}{n}Q(a,d_b(a)) < 3/2.$
\end{claim}
\begin{proof}
    Put $D=k(n-2)d_b(a)/(n(k-1))$. By the definition of $d_b$ and the bound $n\ge3k+2$,
\[
 0\le D=\frac{n-2}{n-1}\frac{k}{k-1}\left(1-\frac{5(n-1)}{21k}\right)
 \le\frac{6k-5}{21(k-1)}\le\frac13.
\]
Substituting $a=1/2$ in \eqref{negmoment} gives
\[
 \frac{k}{n}Q(a,d_b(a))
 =\frac{n-1}{n-k}\left(
 \frac{k}{2(k-1)}+\frac{n-2k}{n-2}\frac D2
 +\frac{n-k}{n-k-1}D\left(\frac12+D\right)\right).
\]
Since $3k+2\le n<4k$, we have
\[
 \frac{n-1}{n-k}\le\frac{3+k^{-1}}{2+2k^{-1}},\qquad
 \frac{k}{k-1}\le1+\frac{3k^{-1}}{2},\qquad
 \frac{n-2k}{n-2}\le\frac23,\qquad
 \frac{n-k}{n-k-1}\le1+\frac {k^{-1}}2.
\]
Using these bounds, $0 < k^{-1} \le1/3$ and $D\le1/3$, we get
\[
 \frac{k}{n}Q(a,d_b(a))
 \le\frac{3+k^{-1}}{2+2k^{-1}}\left(\frac12\left(1+\frac{3k^{-1}}{2}\right)+\frac19
 +\frac5{18}\left(1+\frac {k^{-1}}2\right)\right)
 =\frac{4(3+k^{-1})}9<\frac32. \qedhere
\]
\end{proof}

This disproves the second option in \eqref{ends_in_3_4}. Finally, we consider the inequality at $b$.

\begin{claim}\label{cl:middle-b}
    For $n \ge 3k+2, k \ge 3$ and $b=21k/(10(n-1))$ we have $\ell_t(b) -\frac kn Q(b,0) > 0$.
\end{claim}

\begin{proof}

By \eqref{negmoment} and $n\ge3k+2$,
\[
 \frac{kt}{n}Q(b,0)=\frac{8k^2}{5(k-1)(n-k)}
 \le\frac4{5(1-k^{-2})}.
\]

For the lower bound on $\ell_t(b)$, observe that
\[
 tb=\frac{8k}{5(n-1)}\le\frac8{5(3+k^{-1})},\qquad
 \frac{k}{n}\left(t+\frac1{(n-1)b}\right)
 =\frac{16k+10}{21n}\le\frac{16+10k^{-1}}{21(3+2k^{-1})}\le\frac{16}{63}.
\]
Hence \eqref{test-eq} gives
\[
 t\left(\ell_t(b)-\frac kn Q(b,0)\right)
 \ge\frac{63}{16}\left(1-\frac8{5(3+k^{-1})}\right)-1-\frac4{5(1-k^{-2})}.
\]
The right-hand side is concave on $[0,1/3]$, since $1/(3+v)$ and $1/(1-v^2)$ are convex there. Its values at $0$ and $1/3$ are $3/80$ and $59/400$, respectively, so the right-hand side of the inequality above is positive.
\end{proof}

Since none of the alternatives hold, we get a contradiction, which completes the proof.
\end{proof}

\subsection*{The interval $4k\le n<5k$}

We first bound the proportion $\beta$ of negative $k$-sets among those containing $1$. As in the preceding interval, we apply the bound on $n-k$ elements to the complement of each such set.

\begin{lemma}\label{lem:four-beta}
Suppose $4k<n<5k$, $k\ge3$ and $R<1$. Then
\begin{equation}\label{kappa}
 \beta>\frac{k}{n-1}\left(\frac{16}{9}+k^{-1}\right).
\end{equation}
\end{lemma}
\begin{proof}
Put $\rho=k/(n-k)$ and $\gamma=\PP(X\ge0\mid1\notin A)$. By \eqref{ratio},
\[
 1>R=1-\beta+\gamma/\rho,
 \qquad\text{so}\qquad 0\le\gamma<\rho\beta.
\]
Fix a negative \(k\)-set \(A\) containing \(1\). The weights outside \(A\)
have total \(-x(A)>0\). If \(n=4k+1\), then \(n-k=3k+1\) and we take \(c\) to be
the coefficient in \eqref{31}. Otherwise \(3k+2\le n-k<4k\), and
Theorem~\ref{thm:aux} gives \(c=16/21\). In either case, at least
\(c\binom{n-k-1}{k-1}\) of the \(k\)-sets disjoint from \(A\) have nonnegative sum.

Put $T$ for the operator of averaging over disjoint $k$-sets. Thus for every $k$-set $S\subset[n]\setminus\{1\}$, we define
\[
 (Tf)(S)
 =\frac{1}{\binom{n-k-1}{k}}
 \sum_{V\in\binom{[n]\setminus(S\cup\{1\})}{k}} f(V).
\]
Also put
\[
 J(S)=\one_{\{x(S)\ge0\}},\qquad
 H(S)=\frac1k\sum_{i\in S}\one_{\{x((S\setminus\{i\})\cup\{1\})<0\}}.
\]
For a uniform $S$ and a uniform $i\in S$, the set $(S\setminus\{i\})\cup\{1\}$ is uniform among the $k$-sets containing $1$. Thus $\E H=\beta$ and $\E J=\gamma$. Also $HJ=0$, since replacing $i$ by $1$ can only increase the sum.

Choose a uniformly random ordered pair $(S,V)$ of disjoint $k$-sets avoiding $1$, and choose $i$ uniformly in $S$. Given $A=(S\setminus\{i\})\cup\{1\}$, each $k$-set $V$ disjoint from $A$ leaves exactly $n-2k$ choices for $i$. Thus $V$ is uniform in the complement of $A$, and \eqref{comp} gives
\[
 \ip H{TJ}=\PP(x(A)<0,\ x(V)\ge0)\ge\PP(x(V)\ge0\mid x(A)<0)\beta\ge  c \frac{\binom{n-k-1}{k-1}}{\binom{n-k}{k}} \cdot \beta= c\rho\beta.
\]
We now give an upper bound on the same inner product and then derive the bound for $\beta$ from it.

\begin{claim}
For $\tau=\rho(1-\rho)/2$ we have
\[
 \ip H{TJ}\le (1+\tau)\beta\gamma+
 \left(\rho-\tau-\frac{\rho(1-\rho)^2}{4k}\right)
 \sqrt{\beta(1-\beta)\gamma(1-\gamma)}.
\]
\end{claim}
\begin{proof}
Let $\mathcal U$ map a function on the $k$-sets avoiding $1$ to its average over the extensions of a $(k-1)$-set avoiding $1$. With the uniform inner product on each layer, $\mathcal U^*$ averages over deletions. After deleting one element from $S$, exactly one of the $n-k$ extensions gives back $S$, and the others give a uniformly random Johnson neighbor. Writing $\mathcal L_J'$ for the Johnson Laplacian on $k$-subsets of $[n]\setminus\{1\}$, we get
\[
 \mathcal U^*\mathcal U=I-\frac{n-k-1}{n-k}\mathcal L_J'.
\]
By \eqref{eigen}, the smallest positive eigenvalue of $\mathcal L_J'$ is $(n-1)/(k(n-k-1))$. Thus on mean-zero functions the squared norm of $\mathcal U^*$ is at most
\[
 1-\frac{n-1}{k(n-k)}=(1-k^{-1})(1-\rho k^{-1})=:\sigma^2.
\]
Note that $H=\mathcal U^*f$, where
$f(B)=\one_{\{x(B\cup\{1\})<0\}}$ for every
$(k-1)$-set $B\subseteq[n]\setminus\{1\}$. This indicator has mean $\beta$, so
\[
 \|H-\beta\|_2\le\sigma\sqrt{\beta(1-\beta)}.
\]

By \eqref{eigen}, since $T = I - \mathcal L'_K $, where we write $\mathcal{L}'_K$ for the Kneser Laplacian on
$k$-subsets of $[n] \setminus \{1\}$, the eigenvalues of $T$ on mean-zero functions lie between $-k/(n-k-1)$ and $\rho^2$. Since $\rho^2+\tau=\rho-\tau$, the norm of $T+\tau I$ on this subspace is at most $k/(n-k-1)-\tau$. We shall use
\[
 \sigma\left(\frac{k}{n-k-1}-\tau\right)
 \le\rho-\tau-\frac{\rho(1-\rho)^2}{4k}.
\]
Indeed, $\sigma\le1-(1+\rho)/(2k)$ by the arithmetic-geometric mean inequality. Subtracting the resulting upper bound on the left from $\rho-\tau$ gives
\[
 \frac{\rho(1-\rho)}{4k}
 \frac{1-\rho+\rho(1+\rho)/k}{1-\rho/k}
 \ge\frac{\rho(1-\rho)^2}{4k}.
\]

Since $HJ=0$, we have $\ip{H-\beta}{J-\gamma}=-\beta\gamma$. Therefore by Cauchy--Schwarz we get
\begin{align*}
 \ip H{TJ}
 &=(1+\tau)\beta\gamma+\ip{H-\beta}{(T+\tau I)(J-\gamma)}\\
 &\le(1+\tau)\beta\gamma+
 \sigma\left(\frac{k}{n-k-1}-\tau\right)
 \sqrt{\beta(1-\beta)\gamma(1-\gamma)}.
\end{align*}
The bound on $\sigma(k/(n-k-1)-\tau)$ above gives the claim.
\end{proof}

Recall that by \eqref{ratio} and our assumption we have $1 > R = 1 - \beta + \gamma/\rho$, so $\gamma<\rho\beta\le1/3$, so replacing $\gamma$ by $\rho\beta$ increases the right-hand side. Comparing with $c\rho\beta$ and dividing by $\rho\beta$ gives
\[
 c\le (1+\tau)\beta+
 \left(\rho-\tau-\frac{\rho(1-\rho)^2}{4k}\right)
 \sqrt{(1-\beta)(\rho^{-1}-\beta)}.
\]
Using arithmetic-geometric mean inequality for the square root and expanding gives \[
c\le
\frac{1+\rho}{8}\bigl(1+4\rho+(8-9\rho)\beta\bigr)
-\frac{(1-\rho)^2}{4k}
 \left(\rho(1-\beta)+\frac{1-\rho\beta}{4}\right).
\]

Suppose for a contradiction that \eqref{kappa} fails, so that
\[
 \beta\le\frac{16k/9+1}{n-1}.
\]
We write the first term in the upper bound on $c$ as
\[
 \frac{1+\rho}{8}\bigl(1+4\rho+(8-9\rho)\beta\bigr)
 =\frac{41}{72}(1+\rho)
 +\frac{(1+\rho)(8-9\rho)}8\left(\beta-\frac49\right).
\]
Since $1/4<\rho<1/3$, the coefficient of $\beta-4/9$ is positive
and at most $1$, as $(1+\rho)(8-9\rho)=8-\rho-9\rho^2$.

If $n=4k+1$, then $\beta\le4/9+1/(4k)$. Dropping the subtracted
term in the bound on $c$ and using $\rho<1/3$, we get
\[
 c\le\frac{41}{72}\cdot\frac43+\frac1{4k}
 =\frac{41}{54}+\frac1{4k}
 <\frac79+\frac1{3k},
\]
contrary to the choice of $c$ in \eqref{31}.

Now suppose $n\ge4k+2$. Then
\[
 \beta\le\frac{16k/9+1}{4k+1}
 =\frac49+\frac5{9(4k+1)}
 <\frac49+\frac5{36k}<\frac12,
\]
where the last inequality uses $k\ge3$. Also,
\[
 \frac13-\rho\ge\frac13-\frac{k}{3k+2}
 =\frac2{3(3k+2)}\ge\frac2{11k}.
\]
Substituting these estimates in the display above gives
\[
 \frac{1+\rho}{8}\bigl(1+4\rho+(8-9\rho)\beta\bigr)
 \le\frac{41}{54}-\frac{41}{396k}+\frac5{36k}.
\]
For the subtracted term, $1/4<\rho<1/3$ and $\beta<1/2$ give
\[
 \frac{(1-\rho)^2}{4k}
 \left(\rho(1-\beta)+\frac{1-\rho\beta}{4}\right)
 \ge\frac1{9k}\left(\frac18+\frac5{24}\right)
 =\frac1{27k}.
\]
Combining the two estimates, we obtain
\[
 c\le\frac{41}{54}
 +\frac1k\left(\frac5{36}-\frac{41}{396}-\frac1{27}\right)
 =\frac{41}{54}-\frac1{594k}
 <\frac{16}{21}.
\]
This contradicts $c=16/21$ and proves \eqref{kappa}.
\end{proof}

\begin{proof}[Proof of Theorem~\ref{thm:main}]
By Proposition~\ref{prop:reduction}, it suffices to prove the theorem for $4k\le n\le5k$. For $n=4k$ and $n=5k$ the assertion follows from Proposition~\ref{prop:divisible}. The case $k=1$ follows from the assumption that the total is nonnegative.

For $k=2$ the only remaining value is $n=9$. To prove it, consider arbitrary $n=2j+1$. Let $n_j$ denote the minimum number of positive pairs for the collection with $2j+1$ entries. If $x_1 + x_{2j+1} \ge 0$, then all pairs through $1$ are nonnegative and $n_j \ge 2j$. Otherwise, consider the ordering $x_1 \ge x_2 \ge \ldots\ge x_{2j+1}$. Since the total sum is nonnegative, $x_{j+1} \ge -x_1$. Therefore there are at least $j$ positive pairs through $1$ and at least $n_{j-1}$ positive pairs inside $\{x_2, \ldots,x_{2j}\}$, giving $n_j \ge \min\{2j, j+n_{j-1}\}$. By averaging, we have $n_1 = 1$. Hence $n_2 \ge 3, n_3 \ge 6$ and $n_4 \ge 8$
, as desired.

Suppose now that $4k<n<5k$, $k\ge3$ and $R<1$. Put
\[
 \kappa=\frac{16}{9}+k^{-1},\qquad a=\frac1{3+k^{-1}},\qquad b=\frac1\kappa.
\]
We apply Lemma~\ref{test} with $t=1$. Indeed, $k/(n-k)\le a<b$, and Lemma~\ref{lem:four-beta} gives $\beta>k/((n-1)b)$. For the remaining hypothesis, observe that
\[
 \frac{k(n-2)}{(k-1)(n-1)b}\ge\kappa\ge\frac{16}{9}>
 1+\frac{n-2k}{n-2},
\]
Thus one of the alternatives in \eqref{ends} holds.
Claims~\ref{cl:final-a} and~\ref{cl:final-b} are again purely technical.
They rule out these alternatives at \(a\) and \(b\), respectively.

\begin{claim}\label{cl:final-a}
We have $\ell_1(a)>4/3$ and $(k/n)Q(a,d_b(a))<4/3$.
\end{claim}
\begin{proof}
For fixed $k$ and $0<y<1$, the expression
\[
 \ell_1(y)=\frac nk\frac{1-y}{1+1/((n-1)y)}-1
\]
increases with $n$. Taking $n=4k+1$ gives
\begin{equation}\label{low}
 \ell_1(a)\ge\frac{(4+k^{-1})(1-a)}{1+k^{-1}(3+k^{-1})/4}-1>\frac43.
\end{equation}
After clearing denominators the strict inequality reads $12-19k^{-1}-30k^{-2}-7k^{-3}>0$, which follows from $k^{-1}\le1/3$.

As in the preceding interval, put $D=k(n-2)d_b(a)/(n(k-1))$. Then
\[
 D\le\frac{k}{k-1}(1-a/b)=\frac{11}{9(1-k^{-1})(3+k^{-1})}=:z.
\]
Using $4k+1\le n<5k$, we have
\[
 \frac{n-1}{n-k}\le\frac4{3+k^{-1}},\qquad
 \frac{n-2k}{n-2}\le\frac23,\qquad
 \frac{n-k}{n-k-1}\le\frac{3+k^{-1}}3.
\]
Substitution in \eqref{negmoment} gives
\begin{align*}
 \frac kn Q(a,d_b(a))
 &\le\frac4{3+k^{-1}}\left(
 \frac{a}{1-k^{-1}}+\frac23 az+
 \frac{3+k^{-1}}3 z(a+z)\right)\\
 &=\frac4{(1-k^{-1})(3+k^{-1})^2}
 +\frac{88}{27(1-k^{-1})(3+k^{-1})^3}+\frac43z(a+z).
\end{align*}
For $j=2,3$ the function $(1-x)(3+x)^j$ decreases on $[0,1/3]$, and
\[
 z(a+z)=\frac{11}{9(1-k^{-1})(3+k^{-1})^2}
 \left(1+\frac{11}{9(1-k^{-1})}\right).
\]
Thus all three terms are largest at $k^{-1}=1/3$. Substituting this value gives $(k/n)Q(a,d_b(a))\le1943/1500<4/3$.
\end{proof}

Since $(n-1)/(n-k-1)\le4/3$, this excludes both bounds at $a$ in \eqref{ends}. It remains to consider the inequality at $b$.

\begin{claim}\label{cl:final-b}
We have $\ell_1(b)>(k/n)Q(b,0)$.
\end{claim}
\begin{proof}
By \eqref{negmoment},
\[
 \frac kn Q(b,0)=\frac{n-1}{(n-k)(1-k^{-1})\kappa}.
\]
This decreases with $n$, while $\ell_1(b)$ increases with $n$. It therefore suffices to take $n=4k+1$, where
\[
 \ell_1(b)=\frac{(4+k^{-1})(\kappa-1)}{\kappa(1+k^{-1}\kappa/4)}-1,
 \qquad \frac kn Q(b,0)=\frac4{(3+k^{-1})(1-k^{-1})\kappa}.
\]
Multiplying the difference by $\kappa(1+k^{-1}\kappa/4)$ gives
\[
 (4+k^{-1})(\kappa-1)-
 (1+k^{-1}\kappa/4)\left(\kappa+\frac4{(1-k^{-1})(3+k^{-1})}\right).
\]
Since $k^{-1}\le1/3$, we have $\kappa/4\le5/9$ and
\[
 \frac4{(1-k^{-1})(3+k^{-1})}-\frac43
 =\frac{4k^{-1}(2+k^{-1})}{3(1-k^{-1})(3+k^{-1})}
 \le\frac32 k^{-1}.
\]
Substituting these two upper bounds and $\kappa=16/9+k^{-1}$, we see that the difference after multiplication is at least
\[
 (4+k^{-1})(\kappa-1)-
 (1+5k^{-1}/9)(\kappa+4/3+3k^{-1}/2)
 =\frac{89}{162k}-\frac7{18k^2}>0. \qedhere
\]
\end{proof}

This excludes the last alternative in \eqref{ends}. The resulting contradiction proves the theorem.
\end{proof}

\end{document}